\documentclass[a4paper,11pt]{article}
\usepackage[margin=30mm]{geometry}
\usepackage[T1]{fontenc}
\usepackage{lmodern}
\usepackage{amsmath,amssymb,amsthm,mathtools}
\usepackage{microtype}
\usepackage{enumitem}
\usepackage{booktabs}
\usepackage{xcolor}
\usepackage[colorlinks=true,linkcolor=magenta,citecolor=magenta,urlcolor=blue,
  hypertexnames=false]{hyperref}
\setlist[enumerate]{itemsep=3pt,topsep=5pt}
\newtheorem{maintheorem}{Theorem}[section]
\newtheorem{maincorollary}[maintheorem]{Corollary}
\newtheorem{theorem}{Theorem}[subsection]
\newtheorem{proposition}[theorem]{Proposition}
\newtheorem{lemma}[theorem]{Lemma}
\newtheorem{corollary}[theorem]{Corollary}
\theoremstyle{definition}
\newtheorem{example}[theorem]{Example}
\theoremstyle{remark}
\newtheorem{remark}[theorem]{Remark}
\numberwithin{equation}{subsection}
\newcommand{\F}{\mathbb F}
\newcommand{\PP}{\mathbb P}

\newcommand{\OO}{\mathcal O}
\newcommand{\Jac}{\operatorname{Jac}}
\newcommand{\Aut}{\operatorname{Aut}}
\newcommand{\rank}{\operatorname{rank}}

\newcommand{\Dfour}{\mathbf D_4}
\newcommand{\ssg}{\mathrm{ss}}
\newcommand{\Bmod}{\mathcal B}
\title{The existence of supersingular curves of genus five with\\
a prescribed elliptic quotient in every odd characteristic}
\author{Momonari Kudo\thanks{Department of Information and Communication Engineering,
Fukuoka Institute of Technology, 3-30-1 Wajiro-higashi, Higashi-ku,
Fukuoka 811-0295, Japan.
\href{mailto:m-kudo@fit.ac.jp}{\nolinkurl{m-kudo@fit.ac.jp}}}}
\date{\today}
\begin{document}
\maketitle
\begin{abstract}
Let $k$ be an algebraically closed field of odd characteristic.
For every supersingular elliptic curve $E$ over $k$, we construct a smooth
supersingular nonhyperelliptic curve $H$ of genus five admitting a morphism
of degree two to $E$.
The curve $H$ is a generalized Howe curve whose automorphism group
contains a dihedral group of order eight, and its Jacobian is isogenous
to $\Jac(C)^2\times E$ for a supersingular curve $C$ of genus two.
The main step is to prove that, for every fixed $t\ne0,\pm1$, the family
$y^2=(x^2-U^2)(x^2-V^2)(x-1)(x-t)$ contains a smooth supersingular member.
We prove this by intersecting two plane curves defined by
homogeneous equations obtained from the Hasse--Witt matrix.
A comparison of local intersection multiplicities bounds the total
contribution of the extraneous intersections, including those at infinity,
while a separate calculation with the coefficients excludes singular
members of the affine family.
\end{abstract}
\medskip
% \noindent\textit{2020 Mathematics Subject Classification.}
% Primary 14H45; Secondary 14H30, 14H37, 14H40.
\noindent\textit{MSC 2020.} Primary 14H45; Secondary 14H30, 14H37, 14H40.

\smallskip
\noindent\textit{Keywords.} Supersingular curves, bielliptic curves,
generalized Howe curves, Hasse--Witt matrices, intersection multiplicities.

\section{Introduction}\label{sec:intro}

Throughout this paper, let $k$ be an algebraically closed field of
characteristic $p>2$.
A smooth projective connected curve over $k$ is called
\emph{supersingular} if its Jacobian is isogenous over $k$ to a product
of supersingular elliptic curves.
It is called \emph{superspecial} if its Jacobian is isomorphic to such
a product as an abelian variety over $k$; no compatibility with the
canonical principal polarization is required.
These notions coincide in genus one but differ in higher genus.

Determining whether a supersingular curve of a given genus exists in a
given characteristic is a basic problem concerning the intersection of
the Torelli locus with the supersingular locus.
Supersingular elliptic curves exist in every positive characteristic by
the work of Deuring~\cite{Deuring}.
The same existence statement holds in genus two.
In characteristic two, this follows from the construction of
van der Geer and van der Vlugt~\cite[Theorem~2.1]{vdGvdV}.
For $p=3$, the curve $y^2=x^5+1$ is supersingular
(see~\cite[Section~1]{KHS}).
For $p>3$, the mass formula of
Ibukiyama--Katsura--Oort~\cite[Proposition~3.1]{IKO}
implies the existence of a superspecial curve of genus two.
Every curve of genus two is hyperelliptic.

In genus three, the existence question can be considered separately for
hyperelliptic and nonhyperelliptic curves.
Oort~\cite[Theorems~1.10 and~1.12]{Oort} showed that, in odd
characteristic, the supersingular locus in the moduli space of
smooth curves of genus three has dimension two, whereas its
intersection with the hyperelliptic locus has dimension one.
Thus both hyperelliptic and nonhyperelliptic supersingular curves of
genus three exist in every odd characteristic.

In genus four, Kudo--Harashita--Senda~\cite{KHS} proved existence in
every positive characteristic, using Howe curves for $p>3$.
In genus five, Booher--Pries~\cite[Theorem~1.2]{BP} proved existence for
$p\equiv3\pmod4$ by constructing unramified double covers of curves of
genus three.
More recently, Ray~\cite[Theorem~1.1]{Ray} proved the existence of
supersingular curves of genera five and six in every positive characteristic.
The results for genus five cited above do not allow the elliptic
quotient to be prescribed in advance.

% In this paper, we consider supersingular curves of genus five with a
% prescribed elliptic quotient of degree two.
% In this paper, we consider supersingular curves of genus five with a
% prescribed elliptic quotient of degree two.
In this paper, we consider nonhyperelliptic supersingular curves
of genus five admitting a degree-two morphism to an elliptic curve.
Chang--Dragutinovi\'c--Groen--Lin--Pacheco-Tallaj--Singhal~\cite[Section~4]{CDGLPS}
ask whether, for each $p>2$ and $g\ge5$, there is a smooth supersingular
curve of genus $g$ admitting a degree-two morphism to an elliptic curve.
We answer this question for $g=5$.
In fact, any supersingular elliptic curve can be prescribed as the quotient.

\begin{maintheorem}\label{thm:main}
Let $E$ be a supersingular elliptic curve over an algebraically closed
field $k$ of characteristic $p>2$. There exist a smooth nonhyperelliptic
supersingular curve $H$ of genus five and a morphism $H\to E$ of degree
two. Moreover, $H$ may be chosen so that
\begin{enumerate}[label=\textup{(\arabic*)}]
\item $\Aut_k(H)$ contains a subgroup isomorphic to the dihedral group
$\Dfour$ of order eight;
\item $H$ is a generalized Howe curve with three intermediate quotients
of genera $2,2,1$, the two genus-two quotients being isomorphic; and
\item there is an isogeny whose degree is a power of two
\[
\Jac(C)^2\times E\longrightarrow\Jac(H)
\]
for a smooth supersingular curve $C$ of genus two.
\end{enumerate}
\end{maintheorem}

For $g\ge2$, let $\mathcal M_g$ denote the moduli space of smooth projective connected curves of genus $g$ over $k$.
Write $\Bmod_{E,5}^{\ssg}$ for the locus in $\mathcal M_5$
parametrizing supersingular curves admitting a morphism of degree two to $E$.
We obtain the following immediate consequence.

\begin{maincorollary}\label{cor:bielliptic}
For every supersingular elliptic curve $E$ in odd characteristic,
$\Bmod_{E,5}^{\ssg}$ is nonempty. In particular, a smooth nonhyperelliptic
supersingular curve of genus five exists in every odd characteristic.
\end{maincorollary}

The family used in the proof is a symmetric specialization of the
generalized Howe construction; see Howe~\cite[Section~3]{Howe}
and Katsura--Takashima~\cite{KT}. For $t\in k\smallsetminus\{0,1,-1\}$, put
\[
q(x)=(x^2-U^2)(x^2-V^2),\qquad
C_\pm:\ y_\pm^2=q(x)(x\mp1)(x\mp t).
\]
The substitution $x\mapsto-x$ identifies $C_+$ with $C_-$.
The normalization $H$ of their fiber product has a third quotient
\[
E_t:\ w^2=(x^2-1)(x^2-t^2),
\]
and its Jacobian is isogenous to $\Jac(C_+)^2\times E_t$.
Every elliptic curve over $k$ is isomorphic to some $E_t$.
Consequently, after choosing $t$ for the prescribed $E$, it remains to
find a smooth supersingular $C_+$ while keeping this $t$ fixed.

The principal existence result of this paper is therefore the following.

\begin{maintheorem}[Existence with a fixed parameter]\label{thm:fixed}
For every $t\in k\smallsetminus\{0,1,-1\}$, there exist $U,V\in k$ such that
\begin{equation}\label{eq:fixed-family}
C_{U,V,t}:\quad y^2=(x^2-U^2)(x^2-V^2)(x-1)(x-t)
\end{equation}
is a smooth supersingular curve of genus two. In particular,
\begin{equation}\label{eq:discriminant-open}
UV(U^2-V^2)(U^2-1)(V^2-1)(U^2-t^2)(V^2-t^2)\ne0.
\end{equation}
\end{maintheorem}

Here and throughout, an equation for a square-free hyperelliptic model
denotes its smooth projective model. When a polynomial is allowed to have
multiple roots, we explicitly work with its coefficient matrix, without
assuming that it defines a smooth curve of the expected genus.

% The method based on plane intersections is shared with the joint work
% of Harashita--Kudo--Moriya~\cite{HKM} on supersingular hyperelliptic curves
% of genus four.
In joint work with Harashita and Moriya~\cite{HKM}, we prove that
a smooth supersingular hyperelliptic curve of genus four exists
in every odd characteristic.
The method based on plane intersections is shared with that work.
The coefficient identities for $((z-U^2)(z-V^2))^{(p-1)/2}$, the
obstruction from a double root, and the local comparison at extraneous
intersections also occur in that work.
To make the present paper self-contained, we include complete proofs
of the required lemmas and indicate the corresponding passages of~\cite{HKM}.
The sextic family in~\eqref{eq:fixed-family} has a different restriction
at infinity from the quintic family considered there.
For our family, the three equations for supersingularity have no common
zero at infinity, and the extraneous intersections at infinity are
controlled by the same local comparison as those in the affine chart.
This gives a uniform argument for all odd $p$, without a case distinction
according to $p$ modulo four.

More precisely, put $e=(p-1)/2$ and let
$M=\left(\begin{smallmatrix}a&b\\c&d\end{smallmatrix}\right)$
be the matrix defined in~\eqref{eq:matrix} from the coefficients
of the homogenized family.
Supersingularity is expressed by the simultaneous vanishing of
\[
h_0=ad-bc,\qquad h_1=ab^{p-1}+d^p,\qquad h_2=a^p+c^{p-1}d.
\]
We intersect $h_0=0$ with $h_1=0$.
To bound the contribution from points where $h_2\ne0$, we compare
the intersection multiplicities of these curves with those of
$b=0$ and $d=0$, whose degrees are smaller.
The resulting lower bound for the contribution of the desired points is
\[
12pe^2-(p-1)(2e-1)2e=2(p-1)^2(p+1)>0.
\]
Before carrying out the intersection calculation, we show independently
that every affine common zero of $h_0,h_1,h_2$ defines a square-free sextic.
All steps also apply when $p=3$.

Theorem~\ref{thm:main} concerns supersingularity and does not assert
superspeciality.
Kawakita~\cite{Kawakita} studies generalized Howe curves of genus five
and their twists, decomposes their Jacobians into products of elliptic
curves under suitable hypotheses, and gives conditions and examples
for attaining the Hasse--Weil--Serre bound.
Our result realizes an arbitrary prescribed supersingular elliptic
quotient in every odd characteristic.
Computational constructions of superspecial generalized Howe curves
of genus five are studied by Ohashi~\cite{Ohashi}.
The degree-two morphism in our theorem has an elliptic target and
therefore does not provide the unramified double cover of a curve of
genus three sought in~\cite[Conjecture~1.1]{BP}.

The paper is organized as follows. Section~\ref{sec:howe} describes the
symmetric Howe construction and the choice of the elliptic quotient.
Section~\ref{sec:matrix} recalls the matrix criterion and proves
that every affine common zero of the three equations gives a smooth
genus-two curve.
Section~\ref{sec:coefficients} studies the coefficients of the
projective family and their restrictions to the line at infinity.
Section~\ref{sec:intersection} establishes the positive lower bound
for the sum of intersection multiplicities.
Section~\ref{sec:completion} completes the proofs of the existence
theorems, derives their consequences, and presents an example.

\section{A symmetric family of generalized Howe curves}\label{sec:howe}

We construct a generalized Howe curve from two double covers of
the projective line by isomorphic curves of genus two.
We describe its three intermediate quotients, the resulting isogeny
decomposition of its Jacobian, and a dihedral subgroup of its
automorphism group.
We then show how to choose the parameter $t$ for a prescribed
elliptic quotient.

\subsection{The three quotient curves}\label{subsec:quotients}

Fix $t\in k\smallsetminus\{0,1,-1\}$ and assume that $U,V\in k$ satisfy
\eqref{eq:discriminant-open}. We use the notation $q,C_+,C_-$, and $E_t$
introduced in Section~\ref{sec:intro}.
The branch loci of the two double covers $C_+,C_-\to\PP^1_x$
are, respectively,
\[
\{\pm U,\pm V,1,t\},\qquad \{\pm U,\pm V,-1,-t\},
\]
and they have exactly four points in common. Their union consists of the eight
distinct points
\begin{equation}\label{eq:eight-points}
\{\pm U,\pm V,\pm1,\pm t\}.
\end{equation}

Let $H$ be the smooth projective normalization of
$C_+\times_{\PP^1_x}C_-$. Since the two branch loci differ, the fiber
product is irreducible, and $H$ is a generalized Howe curve
(see~\cite[Section~4]{KT}). The hyperelliptic involutions of $C_+$ and
$C_-$ lift to commuting involutions $\alpha,\beta$ of $H$, given in the
coordinates on the fiber product by
\begin{equation}\label{eq:alpha-beta}
\begin{aligned}
\alpha(x,y_+,y_-)&=(x,-y_+,y_-),\\
\beta(x,y_+,y_-)&=(x,y_+,-y_-).
\end{aligned}
\end{equation}
Thus $H/\langle\beta\rangle\simeq C_+$ and
$H/\langle\alpha\rangle\simeq C_-$. Moreover,
$w=y_+y_-/q(x)$ satisfies $w^2=(x^2-1)(x^2-t^2)$, so
$H/\langle\alpha\beta\rangle\simeq E_t$.

\begin{lemma}\label{lem:genus-five}
The curve $H$ has genus five, and its three intermediate quotients have
genera $2,2,1$, respectively.
\end{lemma}
\begin{proof}
The genus formula for generalized Howe curves
(\cite[Proposition~1]{KT}) gives
\[
g(H)=2(2+2)+1-4=5.
\]
The curves $C_+,C_-$ have genus two, and $E_t$ is a double cover of
$\PP^1$ branched at four distinct points, hence has genus one.
\end{proof}

\subsection{The Jacobian and the dihedral action}\label{subsec:jacobian}

We next study the Jacobian and the automorphisms of $H$.
The three quotient maps give an isogeny decomposition of
the Jacobian, while the symmetry between $C_+$ and $C_-$
provides an additional automorphism of $H$.

Let $\pi_+:H\to C_+$, $\pi_-:H\to C_-$, and $\pi_E:H\to E_t$
be the three quotient maps. We take $(-1,0)$ as the origin of $E_t$ and
identify $E_t$ with $\Jac(E_t)$.

\begin{proposition}\label{prop:jacobian}
There is an isogeny whose degree is a power of two
\[
\Jac(C_+)\times\Jac(C_-)\times E_t\longrightarrow\Jac(H).
\]
In particular,
\begin{equation}\label{eq:jacobian}
\Jac(H)\sim\Jac(C_+)^2\times E_t.
\end{equation}
Furthermore, $H$ is supersingular if and only if both $C_+$ and $E_t$
are supersingular.
\end{proposition}
\begin{proof}
By~\cite[Theorem~3]{KT}, there is a decomposed Richelot isogeny
from $\Jac(H)$ to $\Jac(C_+)\times\Jac(C_-)\times E_t$.
Its dual yields the asserted isogeny, whose degree is a power of two.
The substitution $x\mapsto-x$ induces an isomorphism $C_+\simeq C_-$,
so~\eqref{eq:jacobian} follows.
Supersingularity is invariant under isogeny, and a product is
supersingular if and only if each factor is supersingular.
This proves the last assertion.
\end{proof}

\begin{proposition}\label{prop:automorphisms}
The curve $H$ is nonhyperelliptic, and $\Aut_k(H)$ contains a subgroup
isomorphic to $\Dfour$.
\end{proposition}
\begin{proof}
The covers $C_+\to\PP^1_x$ and $C_-\to\PP^1_x$ have four common
branch points, so
\cite[Theorem~2]{KT} implies that $H$ is nonhyperelliptic.
In addition to $\alpha,\beta$ in~\eqref{eq:alpha-beta}, the equations
admit the automorphism
\begin{equation}\label{eq:tau}
\tau(x,y_+,y_-)=(-x,y_-,y_+).
\end{equation}
We have $\tau^2=1$ and $\tau\alpha\tau=\beta$. Thus $\alpha\tau$
has order four and $\tau(\alpha\tau)\tau=(\alpha\tau)^{-1}$.
Consequently, $\langle\alpha,\beta,\tau\rangle\simeq\Dfour$.
\end{proof}

\subsection{Choosing a prescribed elliptic quotient}\label{subsec:elliptic}

The elliptic quotient $E_t$ depends only on $t$.
The following lemma shows that every elliptic curve over $k$ is
isomorphic to $E_t$ for a suitable choice of this parameter.
We can therefore prescribe the elliptic quotient before choosing
the supersingular quotients of genus two.

\begin{lemma}\label{lem:elliptic}
Every elliptic curve $E$ over $k$ is isomorphic, as a smooth projective
curve, to $E_t$ for some $t\in k\smallsetminus\{0,1,-1\}$.
\end{lemma}
\begin{proof}
Since $k$ is algebraically closed and $p\ne2$, we may write $E$ in
Legendre form
\[
v^2=z(z-1)(z-\lambda),\qquad \lambda\in k\smallsetminus\{0,1\}.
\]
Choose $\rho\in k$ with $\rho^2=\lambda$. Since $\rho\notin\{0,1,-1\}$,
we may set
\begin{equation}\label{eq:t-lambda}
t=\frac{1+\rho}{1-\rho},
\end{equation}
so $t\notin\{0,1,-1\}$. Moreover,
\[
\frac{t-1}{t+1}
=\frac{(1+\rho)-(1-\rho)}{(1+\rho)+(1-\rho)}=\rho,
\]
whence $\lambda=\rho^2=((t-1)/(t+1))^2$.
The projective transformation
\begin{equation}\label{eq:cross-ratio}
z=\frac{t-1}{t+1}\frac{x-1}{x+1}
\end{equation}
sends the four branch points $1,-1,-t,t$ of $E_t$ to
$0,\infty,1,\lambda$, respectively. Over an algebraically closed field
of characteristic different from two, a double cover of $\PP^1$ is
uniquely determined up to isomorphism by its branch divisor.
Thus $E_t\simeq E$.
\end{proof}

To choose a supersingular $E_t$, we may use the Deuring polynomial
\begin{equation}\label{eq:deuring}
D_e(\lambda)=\sum_{i=0}^{e}\binom ei^2\lambda^i,
\qquad e=\frac{p-1}{2}.
\end{equation}
The Legendre curve $v^2=z(z-1)(z-\lambda)$ is supersingular if and only if
$D_e(\lambda)=0$ (see~\cite[Section~4]{KHS}). Since $D_e$ has degree
$e\ge1$, with
\[
D_e(0)=1,\qquad D_e(1)=\binom{p-1}{e}=(-1)^e\ne0,
\]
it has a root in $k\smallsetminus\{0,1\}$. Equation~\eqref{eq:t-lambda}
then gives a supersingular $E_t$.

Consequently, Theorem~\ref{thm:main} follows from Theorem~\ref{thm:fixed}
and Propositions~\ref{prop:jacobian}--\ref{prop:automorphisms}.
We now prove Theorem~\ref{thm:fixed}.

\section{Supersingularity and smoothness}\label{sec:matrix}

We express supersingularity of the genus-two quotient by three
polynomial equations in the entries of its Hasse--Witt matrix.
We then show that every affine common zero of these equations gives
a square-free polynomial in our family.
The coefficient calculations do not assume square-freeness, so they
also apply to degenerate members of the family.

\subsection{Conventions and the three equations}\label{subsec:criterion}

We first fix the matrix convention and recall the algebraic form of
the supersingularity criterion used in~\cite[Proposition~2.3]{KHS}.

Put $e=(p-1)/2$. For any polynomial $f\in k[x]$ of degree at most six,
write
\[
f(x)^e=\sum_{j=0}^{6e}\gamma_jx^j,
\]
where absent coefficients are understood to be zero, and define the
coefficient matrix
\begin{equation}\label{eq:matrix}
M(f)=\begin{pmatrix}
\gamma_{p-1}&\gamma_{2p-1}\\
\gamma_{p-2}&\gamma_{2p-2}
\end{pmatrix}
=\begin{pmatrix}a&b\\c&d\end{pmatrix}.
\end{equation}
If $f$ is square-free of degree five or six, this is a Hasse--Witt
matrix of the smooth curve $C:y^2=f(x)$. We use column vectors for
Frobenius on $H^1(C,\OO_C)$, which acts by
$v\mapsto Mv^{(p)}$. Its second iterate is thus represented by
$MM^{(p)}$; here the superscript $(p)$ means raising every entry to
the $p$th power. The matrix of the Cartier operator with respect to
$(dx/y,x\,dx/y)$ is $(M^{\mathsf T})^{(1/p)}$.
For the conventions, see~\cite{AH}.

For genus-two curves, $p$-rank zero is equivalent to supersingularity.
The $p$-rank is the stable rank of Frobenius, and in dimension two this
rank is zero if and only if its second iterate vanishes. Therefore
\begin{equation}\label{eq:supersingular-matrix}
C\text{ is supersingular}\quad\Longleftrightarrow\quad MM^{(p)}=0.
\end{equation}

Define
\begin{equation}\label{eq:h-def}
h_0=ad-bc,\qquad h_1=ab^{p-1}+d^p,\qquad h_2=a^p+c^{p-1}d.
\end{equation}
% \sharednote{Common calculation: \cite[Proposition~2.3]{KHS};
% cf.\ \cite[Section~3.1]{HKM}.}
We have the purely algebraic equivalence
\begin{equation}\label{eq:three-criterion}
MM^{(p)}=0\quad\Longleftrightarrow\quad h_0=h_1=h_2=0.
\end{equation}
Indeed, if $h_0=0$, or $ad=bc$, then
\[
bc^p=ac^{p-1}d,\qquad cb^p=adb^{p-1}.
\]
Hence
\begin{equation}\label{eq:matrix-factorization}
\begin{aligned}
MM^{(p)}
&=\begin{pmatrix}a&b\\c&d\end{pmatrix}
  \begin{pmatrix}a^p&b^p\\c^p&d^p\end{pmatrix}
 =\begin{pmatrix}
 a^{p+1}+bc^p&ab^p+bd^p\\
 ca^p+dc^p&cb^p+d^{p+1}
 \end{pmatrix}\\
&=\begin{pmatrix}ah_2&bh_1\\ch_2&dh_1\end{pmatrix}
\qquad (h_0=0).
\end{aligned}
\end{equation}
This matrix identity collects the four relations in
\cite[Proposition~2.3, (11)--(14)]{KHS}.
Thus the vanishing of all three forms implies $MM^{(p)}=0$.
Conversely, if $MM^{(p)}=0$, then
$\det(MM^{(p)})=h_0^{p+1}=0$, so $h_0=0$.
The first column of~\eqref{eq:matrix-factorization} gives $h_2=0$,
unless $a=c=0$, in which case $h_2=0$ by definition.
Likewise the second column gives $h_1=0$, including the case $b=d=0$.

The equivalence~\eqref{eq:three-criterion} holds for every
$2\times2$ matrix and does not require $f$ to be square-free.
We may therefore impose the same three equations at parameter values
for which $f$ has multiple roots.

\subsection{Translation and the obstruction from a double root}\label{subsec:double-root}

We derive the transformation formula for the coefficient matrix under
translation from the binomial theorem.
This is the translation case of~\cite[Lemma~2.4]{KHS}; the same
calculation is used in the proof of~\cite[Lemma~4.2.1]{HKM}.
We include the calculation to make explicit that it applies to
polynomials with multiple roots and to characteristic three.

\begin{lemma}\label{lem:translation}
% \sharednote{Compare \cite[Lemma~2.4]{KHS}; the same calculation
% is used in the proof of \cite[Lemma~4.2.1]{HKM}.}
Let $f\in k[x]$ have degree at most six and $r\in k$. Put
$f_r(x)=f(x+r)$ and
$P_r=\left(\begin{smallmatrix}1&0\\r&1\end{smallmatrix}\right)$.
Then
\begin{equation}\label{eq:translation}
\begin{aligned}
M(f_r)&=P_r^{-1}M(f)P_r^{(p)},\\
M(f_r)M(f_r)^{(p)}
&=P_r^{-1}M(f)M(f)^{(p)}P_r^{(p^2)}.
\end{aligned}
\end{equation}
No square-freeness hypothesis on $f$ is required.
\end{lemma}
\begin{proof}
We have $\deg(f^e)\le6e=3p-3$.
Write $f(x)^e$ using~\eqref{eq:matrix} as
\[
f(x)^e=ax^{p-1}+cx^{p-2}+dx^{2p-2}+bx^{2p-1}+R(x).
\]
Every exponent $j$ occurring in $R(x)$ can be expressed as
$j=qp+s$, with $q\in\{0,1,2\}$ and $0\le s<p$.
Since the four exponents $p-2,p-1,2p-2,2p-1$ have been removed,
and $\deg(f^e)\le3p-3$, each such exponent satisfies
$0\le s\le p-3$.
In characteristic $p$, the binomial theorem gives
\[
\begin{aligned}
(x+r)^{qp+s}
&=(x^p+r^p)^q(x+r)^s\\
&=\left(\sum_{\nu=0}^q\binom q\nu
  x^{\nu p}r^{(q-\nu)p}\right)
  \left(\sum_{\mu=0}^s\binom s\mu x^\mu r^{s-\mu}\right)\\
&=\sum_{\nu=0}^q\sum_{\mu=0}^s
 \binom q\nu\binom s\mu
 x^{\nu p+\mu}r^{(q-\nu)p+s-\mu}.
\end{aligned}
\]
Every exponent of $x$ on the right has the form $\nu p+\mu$, with
$0\le\mu\le s\le p-3$.
Since $0\le\mu<p$, its remainder modulo $p$ is $\mu$, which is
neither $p-2$ nor $p-1$.
Consequently, $R(x+r)$ does not contribute to the coefficients of
$x^{p-2},x^{p-1},x^{2p-2},x^{2p-1}$.

We may therefore determine the four entries of $M(f_r)$ by translating
only the four displayed terms of $f(x)^e$.
For example,
\[
(x+r)^{2p-2}=(x^p+r^p)(x+r)^{p-2},\qquad
(x+r)^{2p-1}=(x^p+r^p)(x+r)^{p-1}.
\]
The first expression has no term of degree $p-1$ in $x$,
whereas the coefficient of $x^{p-1}$ in the second is $r^p$.
Thus $a_r=a+r^pb$.

To compute the remaining entries, we denote the coefficient of $x^i$
in a polynomial $g(x)$ by $[x^i]g(x)$.
Only $b(x+r)^{2p-1}$ contributes to $x^{2p-1}$, giving $b_r=b$.
For the coefficient of $x^{2p-2}$, only
$d(x+r)^{2p-2}$ and $b(x+r)^{2p-1}$ contribute.
For the latter, we have
\[
[x^{2p-2}](x+r)^{2p-1}
=[x^{p-2}](x+r)^{p-1}
=\binom{p-1}{p-2}r=-r,
\]
and hence $d_r=d-rb$.
Finally, the four contributions to the coefficient of $x^{p-2}$ are
\[
\begin{aligned}
[x^{p-2}](x+r)^{p-2}&=1,\\
[x^{p-2}](x+r)^{p-1}&=\binom{p-1}{p-2}r=-r,\\
[x^{p-2}](x+r)^{2p-2}&=r^p[x^{p-2}](x+r)^{p-2}=r^p,\\
[x^{p-2}](x+r)^{2p-1}&=r^p[x^{p-2}](x+r)^{p-1}=-r^{p+1}.
\end{aligned}
\]
Thus $c_r=c-ra+r^pd-r^{p+1}b$, and altogether
\begin{equation}\label{eq:translated-entries}
\begin{aligned}
a_r&=a+r^pb,& b_r&=b,\\
c_r&=c-ra+r^pd-r^{p+1}b,&d_r&=d-rb.
\end{aligned}
\end{equation}

Since
\[
P_r^{-1}=\begin{pmatrix}1&0\\-r&1\end{pmatrix},\qquad
P_r^{(p)}=\begin{pmatrix}1&0\\r^p&1\end{pmatrix},
\]
we obtain
\[
\begin{aligned}
P_r^{-1}M(f)P_r^{(p)}
&=\begin{pmatrix}1&0\\-r&1\end{pmatrix}
\begin{pmatrix}a&b\\c&d\end{pmatrix}
\begin{pmatrix}1&0\\r^p&1\end{pmatrix}\\
&=\begin{pmatrix}a&b\\-ra+c&-rb+d\end{pmatrix}
\begin{pmatrix}1&0\\r^p&1\end{pmatrix}\\
&=\begin{pmatrix}
a+r^pb&b\\c-ra+r^pd-r^{p+1}b&d-rb
\end{pmatrix}=M(f_r),
\end{aligned}
\]
proving the first identity in~\eqref{eq:translation}.
Multiplying the first identity by its Frobenius twist gives
\[
\begin{aligned}
M(f_r)M(f_r)^{(p)}
&=P_r^{-1}M(f)P_r^{(p)}
(P_r^{-1})^{(p)}M(f)^{(p)}P_r^{(p^2)}\\
&=P_r^{-1}M(f)M(f)^{(p)}P_r^{(p^2)},
\end{aligned}
\]
as required. All calculations are valid for polynomials with
multiple roots and for $p=3$.
\end{proof}

% The following obstruction is used at the end of the proof of
% \cite[Proposition~5.6]{KHS} and in~\cite[Lemma~4.2.1]{HKM}.
The following obstruction is used at the end of the proof of
\cite[Proposition~5.6]{KHS}.
Its degree-five case is applied in~\cite[Lemma~4.2.1]{HKM}.

\begin{lemma}\label{lem:double-root}
% \sharednote{The argument at the end of the proof of
% \cite[Proposition~5.6]{KHS}; cf.\ \cite[Lemma~4.2.1]{HKM}.}
If $f\in k[x]$ has degree at most six and has a root of multiplicity
exactly two, then $M(f)M(f)^{(p)}\ne0$.
\end{lemma}
\begin{proof}
Let $r$ be such a root and write $f_r(x)=f(x+r)=x^2g(x)$,
where $g(0)\ne0$. Then $f_r(x)^e=x^{p-1}g(x)^e$,
so $a_r=g(0)^e\ne0$ and $c_r=0$. Thus
\[
M(f_r)=\begin{pmatrix}g(0)^e&b_r\\0&d_r\end{pmatrix},
\]
and the upper-left entry of $M(f_r)M(f_r)^{(p)}$ is
\[
a_ra_r^p+b_rc_r^p=a_r^{p+1}=g(0)^{e(p+1)}\ne0.
\]
The assertion for $f$ follows from Lemma~\ref{lem:translation}.
\end{proof}

The preceding lemma does not exclude a polynomial whose multiple roots
all have multiplicity greater than two.
We examine these remaining possibilities for our affine family in the
next subsection.

\subsection{Square-freeness at affine common zeros}\label{subsec:squarefree}

We now apply the obstruction from a double root to the affine family.
The remaining degenerations can be excluded by a direct
calculation with $a,b,c,d$.

Fix $t\in k\smallsetminus\{0,1,-1\}$ and for $U,V\in k$ put
\begin{equation}\label{eq:affine-f}
f(x)=(x^2-U^2)(x^2-V^2)(x-1)(x-t).
\end{equation}
We do not assume that $f$ is square-free; we use the coefficient
matrix $M(f)$ defined in~\eqref{eq:matrix}.

\begin{proposition}\label{prop:squarefree}
If $M(f)M(f)^{(p)}=0$, or equivalently $h_0=h_1=h_2=0$, then
\eqref{eq:discriminant-open} holds. In particular, $f$ is square-free
and $y^2=f(x)$ defines a smooth supersingular curve of genus two.
\end{proposition}
\begin{proof}
Suppose that $f$ has a multiple root. Its six roots, counted with
multiplicity, are $U,-U,V,-V,1,t$. The numbers $1,t$ are distinct and
nonzero. We distinguish three cases.

\medskip\noindent\textbf{Case 1: $U^2\ne V^2$.}
If one of $U,V$ is zero, the other is nonzero, and zero is a root of
multiplicity exactly two. If $UV\ne0$, the four roots
$U,-U,V,-V$ are distinct. A multiple root can then arise only if one
of these roots coincides with $1$ or $t$, and its multiplicity is exactly
two because $1\ne t$. Either way, Lemma~\ref{lem:double-root} contradicts
$M(f)M(f)^{(p)}=0$.

\medskip\noindent\textbf{Case 2: $U^2=V^2\ne0$.}
The roots $U,-U$ are distinct and each has multiplicity at least two in
$f=(x^2-U^2)^2(x-1)(x-t)$.
Each has multiplicity exactly two unless it also equals $1$ or $t$.
If neither root had multiplicity exactly two, we would have
$\{U,-U\}=\{1,t\}$, forcing $t=-1$.
This is excluded, so $f$ has a root of multiplicity exactly two.
Lemma~\ref{lem:double-root} again contradicts $M(f)M(f)^{(p)}=0$.

\medskip\noindent\textbf{Case 3: $U=V=0$.}
Here
\[
f(x)=x^4(x-1)(x-t),\qquad
f(x)^e=x^{4e}(x-1)^e(x-t)^e.
\]
The coefficients with indices $p-1=2e$ and $p-2=2e-1$ vanish,
whereas the coefficient with index $2p-2=4e$ is $t^e$.
Thus $a=c=0$ and $d=t^e\ne0$, so
\[
h_1=ab^{p-1}+d^p=t^{ep}\ne0,
\]
contradicting~\eqref{eq:three-criterion}.

These cases exhaust all multiple-root possibilities, so $f$ is
square-free. Under our assumptions on $t$, pairwise distinctness of its
six roots is equivalent to~\eqref{eq:discriminant-open}.
Since $f$ is now square-free of degree six, $y^2=f(x)$ is a smooth
genus-two curve and is supersingular by~\eqref{eq:supersingular-matrix}.
\end{proof}

\section{The projective family and its coefficients}\label{sec:coefficients}

To apply B\'ezout's theorem, we homogenize the parameters $U,V$
and study the equations $h_0=h_1=h_2=0$ on the resulting
projective plane.
We first derive explicit coefficient formulas and record the
identities for $s_r$ shared with~\cite{HKM}.
We then determine the degrees of the equations and their
restrictions to the line at infinity.

\subsection{Homogenization and coefficient degrees}\label{subsec:degrees}

We introduce a homogenizing parameter $T$ so that the original
affine family is recovered by setting $T=1$.

Throughout the remainder of the existence proof, fix
$t\in k\smallsetminus\{0,1,-1\}$. On the parameter plane
$\PP^2=\PP^2_{U,V,T}$, with $e=(p-1)/2$, set
\begin{equation}\label{eq:homogeneous-family}
F(x)=(x^2-U^2)(x^2-V^2)(x-T)(x-tT),\qquad
F(x)^e=\sum_{j=0}^{6e}\gamma_j(U,V,T)x^j.
\end{equation}
Here $x$ is an auxiliary variable, while $U,V,T$ are homogeneous
coordinates. If all four variables are assigned degree one, each
nonzero coefficient $\gamma_j$ is homogeneous of degree $6e-j$.
The scalar $t$ has degree zero. Define $a,b,c,d,h_0,h_1,h_2$
from these coefficients by~\eqref{eq:matrix} and~\eqref{eq:h-def}.

On the affine chart $T\ne0$, the parameters $U/T,V/T$ recover the
family~\eqref{eq:fixed-family}. More explicitly, replacing $x$ by
$TX$ and $y$ by $T^3Y$ in $y^2=F(x)$ gives the equation with $T=1$.
Thus this chart is the parameter space for Theorem~\ref{thm:fixed}.
The line
\[
L=V(T)\subset\PP^2
\]
is the boundary introduced by this projective compactification.

As in~\cite{HKM}, put
\begin{equation}\label{eq:s-def}
S=U^2+V^2,\qquad Q=U^2V^2,\qquad
G(z)=(z-U^2)(z-V^2)=z^2-Sz+Q,
\end{equation}
and define $s_r\in k[U,V]$ by
\begin{equation}\label{eq:Gm}
G(z)^e=\sum_{r=0}^{2e}s_r(U,V)z^{2e-r}.
\end{equation}
We set $s_r=0$ for $r<0$ or $r>2e$. Expanding the two factors gives
\[
\begin{aligned}
G(z)^e
&=\left(\sum_{i=0}^e\binom ei(-U^2)^iz^{e-i}\right)
  \left(\sum_{j=0}^e\binom ej(-V^2)^jz^{e-j}\right)\\
&=\sum_{i=0}^e\sum_{j=0}^e
 (-1)^{i+j}\binom ei\binom ejU^{2i}V^{2j}z^{2e-i-j}.
\end{aligned}
\]
Thus
\begin{equation}\label{eq:s-explicit}
s_r=s_r(U,V)=(-1)^r
\sum_{\substack{i+j=r\\0\le i,j\le e}}
\binom ei\binom ejU^{2i}V^{2j}.
\end{equation}
Binomial coefficients with out-of-range lower indices are understood
to be zero. In particular, $s_r$ is homogeneous of degree $2r$,
$s_0=1$, and $s_{2e}=Q^e$. For $r=e$, the Deuring polynomial
\eqref{eq:deuring} gives
\begin{equation}\label{eq:s-deuring}
s_e=(-1)^e\sum_{i=0}^e\binom ei^2U^{2i}V^{2e-2i}
=(-1)^eV^{2e}D_e(U^2/V^2),
\end{equation}
where the last expression is used only when $V\ne0$.

To obtain an explicit formula for $\gamma_j$, write
\begin{equation}\label{eq:e-def}
(x-T)^e(x-tT)^e=\sum_{\ell=0}^{2e}e_\ell(t)T^\ell x^{2e-\ell}.
\end{equation}
Indeed,
\[
\begin{aligned}
(x-T)^e(x-tT)^e
&=\left(\sum_{i=0}^e\binom ei(-T)^ix^{e-i}\right)
  \left(\sum_{j=0}^e\binom ej(-tT)^jx^{e-j}\right)\\
&=\sum_{i=0}^e\sum_{j=0}^e(-1)^{i+j}
  \binom ei\binom ejt^jT^{i+j}x^{2e-i-j},
\end{aligned}
\]
so
\begin{equation}\label{eq:e-def2}
e_\ell(t)=(-1)^\ell\sum_{i+j=\ell}\binom ei\binom ejt^j.
\end{equation}
In particular, $e_0=1$ and $e_1=-e(1+t)$. Substituting $z=x^2$
into~\eqref{eq:Gm} and multiplying by~\eqref{eq:e-def} gives
\[
\begin{aligned}
F(x)^e
&=\left(\sum_{r=0}^{2e}s_r(U,V)x^{4e-2r}\right)
  \left(\sum_{\ell=0}^{2e}e_\ell(t)T^\ell x^{2e-\ell}\right)\\
&=\sum_{r=0}^{2e}\sum_{\ell=0}^{2e}
 e_\ell(t)T^\ell s_r(U,V)x^{6e-2r-\ell}.
\end{aligned}
\]
Hence
\begin{equation}\label{eq:gamma-explicit}
\gamma_j=
\sum_{\substack{0\le\ell\le2e\\6e-j-\ell\text{ is even}}}
e_\ell(t)T^\ell s_{(6e-j-\ell)/2}(U,V).
\end{equation}
Each summand has total degree $6e-j$ in $U,V,T$.
Since $a,d$ correspond to the even indices $j=2e,4e$, only even
powers of $T$ occur in $a,d$. Likewise, $b,c$ correspond to the odd
indices $j=4e+1,2e-1$, so only odd powers of $T$ occur in $b,c$.

\subsection{Symmetry, recurrence, and zeros of the coefficients \texorpdfstring{$s_r$}{s\_r}}\label{subsec:simple}

% The following lemmas reproduce the arguments concerning the
% coefficients in~\cite[Sections~3.3--3.4]{HKM}.
% They involve only the polynomial $G(z)^e$ and do not use the
% particular Hasse--Witt matrix considered there.
The following identities and properties of the coefficients $s_r$ are also used in~\cite[Sections~3.3--3.4]{HKM}.
We give proofs here.
The arguments involve only the polynomial $G(z)^e$ and do not use the particular Hasse--Witt matrix considered there.

\begin{lemma}\label{lem:s-reciprocity}
For $0\leq r\leq e$, the identity $ s_{2e-r}=Q^{e-r}s_r$ holds in $k[U,V]$.
\end{lemma}

\begin{proof}
Since $G(z)=z^2-Sz+Q$, direct expansion gives
\[
 z^2G(Q/z)=Q^2-SQz+Qz^2=QG(z).
\]
Taking the $e$-th power and expanding both sides by~\eqref{eq:Gm}, we obtain
\[
 \sum_{r=0}^{2e}s_rQ^{2e-r}z^r
 =z^{2e}G(Q/z)^e=Q^eG(z)^e
 =Q^e\sum_{r=0}^{2e}s_{2e-r}z^r.
\]
Comparing the coefficients of $z^r$ yields $Q^{2e-r}s_r=Q^es_{2e-r}$.
For $0\leq r\leq e$, we have $2e-r=e+(e-r)$ with $e-r\geq0$, so this equality can be written as
\[
 Q^e\bigl(Q^{e-r}s_r-s_{2e-r}\bigr)=0
 \qquad\text{in }k[U,V].
\]
At this stage $U$ and $V$ are indeterminates.
Thus $Q^e=U^{2e}V^{2e}$ is a nonzero polynomial, and $k[U,V]$ is an integral domain.
It follows that $Q^{e-r}s_r-s_{2e-r}$ is the zero polynomial.
We may now evaluate this identity at any pair of elements of $k$, including pairs for which $Q=0$.
\end{proof}

\begin{lemma}\label{lem:s-adjacent}
The coefficients $s_0,\ldots,s_{2e}$ in~\eqref{eq:Gm} satisfy the three-term recurrence
\begin{equation}\label{eq:central-recurrence}
 (r+1)s_{r+1}-(r-e)Ss_r+rQs_{r-1}=0
 \qquad(0\leq r\leq2e).
\end{equation}
At any point with $Q\neq0$, no two consecutive coefficients among $s_0,\ldots,s_{2e}$ vanish simultaneously.
\end{lemma}

\begin{proof}
Differentiating $G(z)^e$ formally with respect to $z$ gives $(G(z)^e)'=eG(z)^{e-1}G'(z)$.
Multiplying by $G(z)$ allows us to express both sides in terms of the coefficients of $G(z)^e$ itself.
Indeed,
\[
 G(z)(G(z)^e)'=eG'(z)G(z)^e,
\]
so~\eqref{eq:Gm} gives
\[
 (z^2-Sz+Q)\sum_{j=0}^{2e-1}(2e-j)s_j z^{2e-j-1}
 =e(2z-S)\sum_{j=0}^{2e}s_j z^{2e-j}.
\]
On the left, multiplication by $z^2$, $-Sz$ and $Q$ contributes to the coefficient of $z^{2e-r}$ for $j=r+1,r,r-1$, respectively.
On the right the corresponding indices are $r+1$ and $r$.
Comparing coefficients and using the convention on out-of-range indices gives
\[
 (2e-r-1)s_{r+1}-(2e-r)Ss_r+(2e-r+1)Qs_{r-1}
 =2e s_{r+1}-eSs_r.
\]
Rearranging, we find
\[
 (r+1)s_{r+1}-(r-e)Ss_r-(2e-r+1)Qs_{r-1}=0.
\]
Since $2e+1=p$, we have $2e-r+1=-r$ in $k$, which proves~\eqref{eq:central-recurrence}.

Now fix a point with $Q\neq0$ and evaluate the coefficients there.
Since $G$ is monic, $s_0=1$.
If two consecutive coefficients vanish, we must therefore have $s_r=s_{r+1}=0$ for some $1\leq r\leq2e-1$.
By~\eqref{eq:central-recurrence}, we then have $rQs_{r-1}=0$.
Since $1\leq r\leq2e-1=p-2$ and $Q\neq0$, it follows that $s_{r-1}=0$.
Repeating this argument with the pair $s_{r-1},s_r$ and proceeding downwards, we obtain $s_0=0$, a contradiction.
\end{proof}

In particular, if $1\leq r\leq2e-1$, then
\begin{equation}\label{eq:nonzero-neighbor}
 Q\neq0,\quad s_r=0\quad\Longrightarrow\quad s_{r-1}s_{r+1}\neq0.
\end{equation}

We next count the zeros of $s_r$.
We record the following elementary fact about homogeneous polynomials in two variables, since we will also use it to study common components of plane curves.

\begin{lemma}\label{lem:binary-form}
Let $L(U,V)\in k[U,V]$ be a nonzero homogeneous polynomial of positive degree $N$.
Then $L$ has $N$ zeros on $\mathbb P^1(k)$, counted with multiplicity.
Moreover, $[u:v]$ is a zero of $L$ if and only if $vU-uV$ divides $L$.
\end{lemma}

\begin{proof}
Put $N'=\deg_U L(U,1)$.
Since $k$ is algebraically closed, we can factor $L(U,1)$ into linear factors and homogenize to obtain
\[
 L(U,V)=cV^{N-N'}\prod_{j=1}^{N'}(U-u_jV)
 \qquad(c\in k^\times,\ u_j\in k).
\]
The factor $V$ corresponds to the point $[1:0]$, and $U-u_jV$ corresponds to $[u_j:1]$.
The multiplicity of each point is the multiplicity of its linear factor.
This proves both assertions, including the case $N'=0$.
\end{proof}

\begin{lemma}\label{lem:simple}
For every $1\leq r\leq e$, the polynomial $s_r(U,V)$ has exactly $2r$ distinct zeros on $\mathbb P^1(k)$.
At each such zero we have $UV(U^2-V^2)s_{r-1}\neq0$.
\end{lemma}

\begin{proof}
Fix $1\leq r\leq e$.
By~\eqref{eq:s-explicit}, we have $s_r(1,0)=s_r(0,1)=(-1)^r\binom er\neq0$, where the last inequality follows from $r\leq e<p$.
Thus $UV\neq0$ at every zero of $s_r$.
In particular, $Q\neq0$ there, so Lemma~\ref{lem:s-adjacent} shows that $s_{r-1}$ does not vanish at any zero of $s_r$.

To prove simplicity, we would like to express a derivative of $s_r$ in terms of this nonvanishing coefficient.
In~\eqref{eq:Gm}, the term involving $s_{r-1}$ has exponent $2e-r+1$ in $z$.
% Differentiation with respect to $z$ lowers this exponent to $2e-r$, the exponent of the term involving $s_r$.
% We therefore look for a relation between the derivative with respect to $z$ and the derivatives with respect to $U,V$.
From $G(z)=(z-U^2)(z-V^2)$ we have
\[
 \frac{\partial G}{\partial U}=-2U(z-V^2),\qquad
 \frac{\partial G}{\partial V}=-2V(z-U^2),\qquad
 \frac{\partial G}{\partial z}=(z-V^2)+(z-U^2).
\]
Multiplying the first two derivatives by $V$ and $U$, respectively, gives the same factor $-2UV$ in front of the two summands of $\partial G/\partial z$.
Hence
\[
 V\frac{\partial G}{\partial U}+U\frac{\partial G}{\partial V}
 =-2UV\frac{\partial G}{\partial z}.
\]
Multiplying both sides by $eG(z)^{e-1}$ and using the chain rule, we obtain
\begin{equation}\label{eq:central-generating-derivative}
 V\frac{\partial G^e}{\partial U}+U\frac{\partial G^e}{\partial V}
 =-2UV\frac{\partial G^e}{\partial z}.
\end{equation}
By~\eqref{eq:Gm}, the derivatives in this identity are
\begin{align*}
 \frac{\partial G^e}{\partial U}=\sum_{j=0}^{2e}\frac{\partial s_j}{\partial U}z^{2e-j},\quad
 \frac{\partial G^e}{\partial V}
 =\sum_{j=0}^{2e}\frac{\partial s_j}{\partial V}z^{2e-j},\quad
 \frac{\partial G^e}{\partial z}
 =\sum_{j=0}^{2e-1}(2e-j)s_jz^{2e-j-1}.
\end{align*}
% Thus $z^{2e-r}$ occurs for $j=r$ in the first two sums and for $j=r-1$ in the last sum.
Comparing the coefficients of $z^{2e-r}$ in~\eqref{eq:central-generating-derivative} yields
\begin{equation}\label{eq:central-derivative}
 V\frac{\partial s_r}{\partial U}+U\frac{\partial s_r}{\partial V}
 =-2UV(2e-r+1)s_{r-1}=2rUVs_{r-1},
\end{equation}
where we have again used $2e+1=p=0$ in $k$.

At a zero of $s_r$, the right-hand side of~\eqref{eq:central-derivative} is nonzero, since $2r\leq2e=p-1$, $UV\neq0$ and $s_{r-1}\neq0$.
Thus the two partial derivatives of $s_r$ cannot vanish simultaneously there.
Since $s_r(1,0)\neq0$, every zero can be written as $[u:1]$.
Euler's identity for a homogeneous polynomial of degree $2r$ gives
\[
 u\frac{\partial s_r}{\partial U}(u,1)+\frac{\partial s_r}{\partial V}(u,1)
 =2rs_r(u,1)=0.
\]
If $\partial s_r/\partial U$ vanished at $(u,1)$, this equality would force $\partial s_r/\partial V$ to vanish there as well.
It follows that
\[
 \left.\frac{d}{dU}s_r(U,1)\right|_{U=u}
 =\frac{\partial s_r}{\partial U}(u,1)\neq0.
\]
Every root of $s_r(U,1)$ is therefore simple.
As $s_r(1,0)\neq0$, the polynomial $s_r(U,1)$ has degree $2r$.
Lemma~\ref{lem:binary-form} now gives exactly $2r$ distinct zeros on $\mathbb P^1(k)$.

Finally, if $U^2=V^2\neq0$, then
\[
 G(z)^e=(z-U^2)^{p-1}
 =\frac{(z-U^2)^p}{z-U^2}
 =\frac{z^p-(U^2)^p}{z-U^2}
 =\sum_{j=0}^{p-1}U^{2j}z^{p-1-j}.
\]
Since $2e=p-1$, comparison with~\eqref{eq:Gm} gives $s_r=U^{2r}\neq0$.
This excludes $U^2=V^2$ at a zero of $s_r$ and completes the proof.
\end{proof}

\subsection{Restriction to the line at infinity}\label{subsec:infinity}

We now compute the restrictions of $a,b,c,d$ to the line $L=V(T)$.
For a homogeneous polynomial $A(U,V,T)$, write
$A|_{T=0}=A(U,V,0)$.

\begin{lemma}\label{lem:infinity}
The coefficient matrix satisfies
\begin{equation}\label{eq:matrix-infinity}
a|_{T=0}=Q^e,\qquad
b|_{T=0}=c|_{T=0}=0,\qquad d|_{T=0}=s_e.
\end{equation}
Moreover, there is a homogeneous polynomial $B\in k[U,V,T]$
of degree $2e-2$ such that $b=TB$ and
\begin{equation}\label{eq:b-first}
B|_{T=0}=-e(1+t)s_{e-1}.
\end{equation}
At every point $P\in L$ where $d(P)=0$, the dehomogenization of $B$
in an affine chart containing $P$ is a unit in $\OO_{\PP^2,P}$, and
the corresponding local equations satisfy
\[
(b)\OO_{\PP^2,P}=(T)\OO_{\PP^2,P}.
\]
\end{lemma}
\begin{proof}
Setting $T=0$ in~\eqref{eq:homogeneous-family} gives
\[
F(x)^e=x^{2e}G(x^2)^e=\sum_{r=0}^{2e}s_rx^{6e-2r}.
\]
The indices $2p-1=4e+1$ and $p-2=2e-1$ defining $b,c$
are odd, so their coefficients are zero.
For $a$, the exponent $p-1=2e$ corresponds to $r=2e$, giving
$s_{2e}=Q^e$; for $d$, $2p-2=4e$ corresponds to $r=e$.
This proves~\eqref{eq:matrix-infinity}.

To find the term linear in $T$ in $b$, set $j=4e+1$ and $\ell=1$
in~\eqref{eq:gamma-explicit}. The corresponding index of $s_r$ is
$r=e-1$, and $e_1=-e(1+t)$. Since only odd powers of $T$ occur,
\begin{equation}\label{eq:b-expansion}
b=-e(1+t)s_{e-1}T+T^3B_3.
\end{equation}
Here $B_3\in k[U,V,T]$ is either zero or homogeneous of degree
$2e-4$ when $e\ge2$, and we set $B_3=0$ when $e=1$. Taking
$B=-e(1+t)s_{e-1}+T^2B_3$ gives the required polynomial of degree
$2e-2$, with $b=TB$ and~\eqref{eq:b-first}.

Finally, let $P\in L$ satisfy $d(P)=0$. Then
$s_e(P)=0$ by~\eqref{eq:matrix-infinity}; Lemma~\ref{lem:simple}
ensures $s_{e-1}(P)\ne0$. Since $e\ne0$ and $t\ne-1$, we have
$B(P)=-e(1+t)s_{e-1}(P)\ne0$.
After dehomogenization in an affine chart containing $P$, this says
that $B$ is a unit in $\OO_{\PP^2,P}$.
The equality of ideals follows from $b=TB$.
\end{proof}

\begin{proposition}\label{prop:degrees}
All the forms $a,b,c,d,h_0,h_1,h_2\in k[U,V,T]$ are nonzero.
Their degrees are
\begin{equation}\label{eq:entry-degrees}
\deg(a,b,c,d)=(4e,2e-1,4e+1,2e)
\end{equation}
and
\begin{equation}\label{eq:h-degrees}
\deg h_0=6e,\qquad \deg h_1=2pe,\qquad \deg h_2=4pe.
\end{equation}
On $L=V(T)$, we have
\begin{equation}\label{eq:h-infinity}
h_0|_{T=0}=Q^es_e,\qquad
h_1|_{T=0}=s_e^p,\qquad h_2|_{T=0}=Q^{ep}.
\end{equation}
\end{proposition}
\begin{proof}
The degrees of $a,b,c,d$ follow from the indices of the
coefficients used in~\eqref{eq:matrix}. Lemma~\ref{lem:infinity} shows that $a,d\ne0$.
It also implies $b\ne0$, because $e_1=-e(1+t)\ne0$ and
$s_{e-1}$ is not the zero polynomial.
For $c$, the term linear in $T$ in~\eqref{eq:gamma-explicit} is
\[
-e(1+t)s_{2e}T=-e(1+t)Q^eT\ne0.
\]
Thus each polynomial in~\eqref{eq:entry-degrees} is nonzero and has
the stated degree.
In each expression in~\eqref{eq:h-def}, its two terms have the same
degree. For instance,
\[
\deg(ab^{p-1})=4e+(2e-1)(p-1)=2pe=\deg(d^p).
\]
The analogous computations give the degrees of $h_0,h_2$, provided
they are nonzero. Substitution of~\eqref{eq:matrix-infinity} into
\eqref{eq:h-def} gives~\eqref{eq:h-infinity}; all three restrictions
are nonzero, completing the proof.
\end{proof}

\begin{corollary}\label{cor:no-triple-infinity}
The forms $h_0,h_1,h_2$ have no common zero on $L=V(T)$.
The common zeros of $h_0,h_1$ on $L$ are exactly the $2e$ distinct
zeros of $s_e$, and $h_2$ is nonzero at each of them.
\end{corollary}
\begin{proof}
On $L$, equation $h_1=0$ is equivalent to $s_e=0$ by
\eqref{eq:h-infinity}. At any such point, Lemma~\ref{lem:simple}
gives $Q\ne0$, and hence $h_2=Q^{ep}\ne0$; also
$h_0=Q^es_e=0$.
\end{proof}

This corollary describes the main difference from the calculation
at infinity for the quintic family used in~\cite{HKM} to construct
curves of genus four.
In our sextic family, every common zero of $h_0,h_1$ on $L$ is
extraneous.
Thus the intersection calculation requires no separate subtraction
for common zeros of all three equations at infinity.

\section{Plane intersections and extraneous contributions}\label{sec:intersection}

We prove the existence of a common zero of $h_0,h_1,h_2$ by
intersecting the curves $h_0=0$ and $h_1=0$.
We first show that $b=0$ and $d=0$ have no common component, and
then prove the same for $h_0=0$ and $h_1=0$.
A local comparison then bounds the contribution of the points where
$h_2$ does not vanish.
Subtracting this bound from the total intersection multiplicity
leaves a positive contribution from the desired common zeros.

\subsection{The intersection of two auxiliary curves}\label{subsec:bd}

For two plane curves $f=0$ and $g=0$ with no common component
through $P\in\PP^2_{U,V,T}$, we denote their intersection
multiplicity at $P$ by $I_P(f,g)$. After dehomogenizing in an affine chart containing $P$,
this is
\begin{equation}\label{eq:intersection-length}
I_P(f,g)=\dim_k\bigl(\OO_{\PP^2,P}/(f,g)\bigr).
\end{equation}
All closed points are $k$-rational because $k$ is algebraically closed.
The dimension in~\eqref{eq:intersection-length} therefore equals the
length of the quotient as an $\OO_{\PP^2,P}$-module.
Multiplying a local defining equation by a unit does not change this
quotient or its dimension. We use the standard additivity of local intersection
multiplicities and B\'ezout's theorem; see~\cite[Chapters~3 and~5]{Fulton}.

We first examine $b=d=0$.
The smaller degrees of $b,d$ will give an upper bound for the
contribution of the points of $V(h_0,h_1)$ at which $h_2\ne0$.

\begin{lemma}\label{lem:bd-proper}
The curves $b=0$ and $d=0$ have no common component. Their
intersection on $L=V(T)$ consists of the $2e$ zeros of $s_e$, and
\begin{equation}\label{eq:bd-transverse}
I_P(b,d)=1\qquad(P\in V(b,d)\cap L).
\end{equation}
\end{lemma}
\begin{proof}
By~\eqref{eq:matrix-infinity}, their common zeros on $L$ are exactly
the zeros of $s_e$. Fix such a point. Lemma~\ref{lem:simple} allows
us to write $P=[u:1:0]$. On the chart $V=1$, use coordinates $U,T$ and
put
\[
R=k[U,T]_{(U-u,T)}=\OO_{\PP^2,P}.
\]
Lemma~\ref{lem:infinity} gives $b=TB$ with $B$ a unit in $R$,
so $(b,d)R=(T,d)R$. Modulo $T$, we have
$d\equiv s_e(U,1)\pmod{Tk[U,T]}$, and $s_e(U,1)$ has a simple
root at $u$. It is therefore a unit times $U-u$ in
$k[U]_{(U-u)}$. Consequently,
\[
(b,d)R=(T,d)R=(T,U-u)R,\qquad
R/(b,d)R=R/(T,U-u)R\cong k,
\]
which proves~\eqref{eq:bd-transverse}.

Suppose that an irreducible curve $\Gamma$ is a common component
of $b=0$ and $d=0$, and let $f_\Gamma$ be an irreducible
homogeneous polynomial defining $\Gamma$. Since $d|_{T=0}=s_e$ is not identically zero,
$\Gamma\ne L$, so $f_\Gamma$ is not divisible by $T$.
Thus $f_\Gamma(U,V,0)$ is a nonzero homogeneous binary form of
positive degree. By Lemma~\ref{lem:binary-form}, it has a zero
$[u:v]\in\PP^1$. Hence $P=[u:v:0]\in\Gamma\cap L$.
Since $P$ is also a zero of $s_e$, Lemma~\ref{lem:simple}
gives $v\ne0$. Rescale and write $P=[\xi:1:0]$.

In $R=\OO_{\PP^2,P}=k[U,T]_{(U-\xi,T)}$, with $f_\Gamma$
dehomogenized by setting $V=1$, we have
\[
(b,d)R\subseteq(f_\Gamma)R.
\]
On the other hand, the computation above shows that
$(b,d)R=(T,U-\xi)R=\mathfrak m_P$, the maximal ideal of $R$.
Since $f_\Gamma(P)=0$, we obtain
\[
\mathfrak m_P=(b,d)R\subseteq(f_\Gamma)R\subseteq\mathfrak m_P,
\]
and hence $\mathfrak m_P=(f_\Gamma)R$.
This is impossible: the classes of $U-\xi$ and $T$ form a basis of
$\mathfrak m_P/\mathfrak m_P^2$ over $k$, so
$\dim_k(\mathfrak m_P/\mathfrak m_P^2)=2$ and the maximal ideal
cannot be principal. The contradiction completes the proof.
\end{proof}

Since $\deg b=2e-1>0$ and $\deg d=2e>0$, B\'ezout's theorem gives
\begin{equation}\label{eq:bd-total}
\sum_{P\in V(b,d)}I_P(b,d)=(2e-1)2e.
\end{equation}
In particular, $V(b,d)$ is finite, including when $e=1$.

\subsection{Extraneous points and the absence of common components}\label{subsec:extraneous}

We identify the extraneous intersections of $h_0=0$ and $h_1=0$
in terms of $b,d$.
The finiteness of $V(b,d)$ will then rule out a common component of
$h_0=0$ and $h_1=0$.

Define the projective sets
\begin{equation}\label{eq:sets}
Z=V(h_0,h_1),\qquad
\mathcal S=V(h_0,h_1,h_2),\qquad
\mathcal E=Z\smallsetminus V(h_2).
\end{equation}
Thus $Z=\mathcal S\sqcup\mathcal E$. The set $\mathcal S$ is the
desired common zero set, whereas $\mathcal E$ consists of extraneous
intersections of the first two equations. At this point we have not
yet established that $Z$ is finite.

\begin{lemma}\label{lem:extraneous}
% \sharednote{Compare \cite[Lemma~4.3.1]{HKM}; the same algebraic
% argument is valid throughout the projective parameter plane.}
The set $\mathcal E$ of extraneous points satisfies
\begin{equation}\label{eq:extraneous}
\mathcal E=V(b,d)\smallsetminus V(a).
\end{equation}
Moreover, on $L=V(T)$,
\[
\mathcal E\cap L=Z\cap L=V(b,d,T)=V(s_e,T),
\]
and this set consists of exactly $2e$ points.
\end{lemma}
\begin{proof}
The definitions give the homogeneous polynomial identity
\begin{equation}\label{eq:h-congruence}
a^{p-1}h_1-b^{p-1}h_2
=d\bigl((ad)^{p-1}-(bc)^{p-1}\bigr)\in(h_0).
\end{equation}
Indeed, $ad-bc=h_0$ divides the right-hand side.
For $P\in\mathcal E$, we have $h_0(P)=h_1(P)=0$ and $h_2(P)\ne0$.
The identity forces $b(P)=0$; then $h_1(P)=d(P)^p$ gives $d(P)=0$,
and $h_2(P)=a(P)^p\ne0$ gives $a(P)\ne0$.
Conversely, if $b(P)=d(P)=0$ and $a(P)\ne0$, then
$h_0(P)=h_1(P)=0$ and $h_2(P)=a(P)^p\ne0$.
This proves~\eqref{eq:extraneous}.

By~\eqref{eq:matrix-infinity}, on $L$ we have $b=0$ and $d=s_e$,
so $V(b,d,T)=V(s_e,T)$. Corollary~\ref{cor:no-triple-infinity}
identifies the latter set with $Z\cap L$. At every zero of $s_e$,
Lemma~\ref{lem:simple} gives $Q\ne0$, so
$a|_{T=0}=Q^e\ne0$. Hence all these points belong to $\mathcal E$
by~\eqref{eq:extraneous}, proving the displayed equalities.
Lemma~\ref{lem:simple} gives their number, $2e$.
\end{proof}

\begin{lemma}\label{lem:h-proper}
The curves $h_0=0$ and $h_1=0$ have no common component.
\end{lemma}
\begin{proof}
Suppose that $\Gamma$ is a common irreducible curve component.
By~\eqref{eq:h-infinity}, neither $h_0$ nor $h_1$ vanishes
identically on $L$. Thus $\Gamma\ne L$, and $\Gamma$ meets $L$.
If $h_2$ vanishes identically on $\Gamma$, every point of
$\Gamma\cap L$ is a common zero of $h_0,h_1,h_2$ on $L$,
contrary to Corollary~\ref{cor:no-triple-infinity}.

Otherwise, because $\Gamma$ is irreducible,
$\Gamma\smallsetminus V(h_2)$ is a nonempty dense open subset of
$\Gamma$. It lies in $\mathcal E$, and hence in $V(b,d)$ by
Lemma~\ref{lem:extraneous}. Since $\Gamma$ and $V(b,d)$ are closed
in $\PP^2$, we obtain
\[
\Gamma=\overline{\Gamma\smallsetminus V(h_2)}\subseteq V(b,d).
\]
But $V(b,d)$ is finite by Lemma~\ref{lem:bd-proper}, whereas the
curve $\Gamma$ has infinitely many $k$-points. This is a contradiction.
\end{proof}

Thus $Z,\mathcal S,\mathcal E$ are all finite sets. By B\'ezout's theorem
and~\eqref{eq:h-degrees},
\begin{equation}\label{eq:h-total}
\sum_{P\in Z}I_P(h_0,h_1)=(6e)(2pe)=12pe^2.
\end{equation}
All these intersection multiplicities are finite positive integers.

\subsection{The local comparison at every extraneous point}\label{subsec:local}

% We apply the local comparison in~\cite[Lemma~7.2.1]{HKM} also at
% points on the line at infinity.
We use the same local argument as in the proof of
\cite[Lemma~7.2.1]{HKM}, including at points on the line at infinity.
In that work the extraneous points under consideration lie in the
chart $T\ne0$; in our family, $\mathcal E$ also contains points on $L$.
We therefore carry out the calculation in an affine chart containing
the point in question.

\begin{lemma}\label{lem:local-comparison}
For every $P\in\mathcal E$,
\begin{equation}\label{eq:local-comparison}
I_P(h_0,h_1)=(p-1)I_P(b,d).
\end{equation}
\end{lemma}
\begin{proof}
Choose one of $U,V,T$ that is nonzero at $P$, and dehomogenize all
forms using that coordinate. The definitions in~\eqref{eq:h-def}
and the identity~\eqref{eq:h-congruence} remain valid because the
terms on each side have the same homogeneous degree. Use the same
letters for the resulting elements of $R=\OO_{\PP^2,P}$.

By Lemma~\ref{lem:extraneous}, $a$ is a unit in $R$, while $b,d$
lie in its maximal ideal. Also $h_2$ is a unit by the definition of
$\mathcal E$. Modulo $(h_0)$, identity~\eqref{eq:h-congruence} gives
\[
a^{p-1}h_1\equiv b^{p-1}h_2\pmod{h_0R}.
\]
Since $a,h_2$ are units,
\begin{equation}\label{eq:local-ideals}
(h_0,h_1)R=(h_0,b^{p-1})R,\qquad
(h_0,b)R=(ad-bc,b)R=(d,b)R.
\end{equation}
The equality $(h_0,b)R=(d,b)R$ uses the fact that $a$ is a unit.
By Lemma~\ref{lem:bd-proper}, $I_P(b,d)$ is finite, so
$I_P(h_0,b)$ is finite by~\eqref{eq:local-ideals}.
Repeated application of the additivity of local intersection
multiplicities with respect to products gives
\[
\begin{aligned}
I_P(h_0,h_1)
&=I_P(h_0,b^{p-1})
=(p-1)I_P(h_0,b)
=(p-1)I_P(b,d).
\end{aligned}
\]
\end{proof}

% The exact contribution at infinity is available but not needed for
% the existence proof. It could be inserted as a corollary:
% \sum_{P\in Z\cap L}I_P(h_0,h_1)=2e(p-1)=4e^2.

\subsection{A positive lower bound}\label{subsec:bezout}

The local comparison bounds the total contribution of $\mathcal E$
by $(p-1)$ times the total intersection multiplicity of $b=0$ and $d=0$.
We now compare this upper bound with the total intersection
multiplicity of $h_0=0$ and $h_1=0$.

\begin{proposition}\label{prop:residual}
The common zero set $\mathcal S$ is nonempty and contained in the affine
chart $T\ne0$. Moreover,
\begin{equation}\label{eq:positive-bound}
\sum_{P\in\mathcal S}I_P(h_0,h_1)
\ \ge\ 16e^2(e+1)=2(p-1)^2(p+1).
\end{equation}
\end{proposition}
\begin{proof}
By~\eqref{eq:extraneous}, every point of $\mathcal E$ is a common
zero of $b,d$. Hence Lemma~\ref{lem:local-comparison} and
\eqref{eq:bd-total} give
\begin{equation}\label{eq:extraneous-bound}
\begin{aligned}
\sum_{P\in\mathcal E}I_P(h_0,h_1)
&=(p-1)\sum_{P\in\mathcal E}I_P(b,d)\\
&\le(p-1)\sum_{P\in V(b,d)}I_P(b,d)
=(p-1)(2e-1)2e.
\end{aligned}
\end{equation}
The disjoint union $Z=\mathcal S\sqcup\mathcal E$, together with
\eqref{eq:h-total} and~\eqref{eq:extraneous-bound}, yields
\begin{equation}\label{eq:residual-calculation}
\begin{aligned}
\sum_{P\in\mathcal S}I_P(h_0,h_1)
&=12pe^2-\sum_{P\in\mathcal E}I_P(h_0,h_1)\\
&\ge12pe^2-(p-1)(2e-1)2e\\
&=12(2e+1)e^2-4e^2(2e-1)=16e^2(e+1)>0.
\end{aligned}
\end{equation}
Thus $\mathcal S$ is nonempty.
Corollary~\ref{cor:no-triple-infinity} shows that $\mathcal S\cap L$
is empty.
Substituting $e=(p-1)/2$ gives the second expression in
\eqref{eq:positive-bound}.
\end{proof}

\begin{remark}\label{rem:counting}
The lower bound~\eqref{eq:positive-bound} concerns the sum of
intersection multiplicities, not the number of distinct parameter pairs
or isomorphism classes of curves. We make no assertion about
reducedness or transversality at points of $\mathcal S$.
\end{remark}

\section{Proofs of the existence theorems and consequences}\label{sec:completion}

We prove Theorem~\ref{thm:fixed} by combining the existence of an
affine common zero with Proposition~\ref{prop:squarefree},
which shows that the corresponding polynomial is square-free.
The generalized Howe construction then gives
Theorem~\ref{thm:main}.
We conclude with consequences for elliptic quotients and their moduli,
and an example in characteristic seven.

\subsection{Proof of the existence theorem for a fixed parameter}\label{subsec:fixed-proof}

The required genus-two curve is obtained from any point of
$\mathcal S$.
Proposition~\ref{prop:residual} supplies such a point, and
Proposition~\ref{prop:squarefree} ensures that the corresponding
sextic is square-free.

\begin{proof}[Proof of Theorem~\ref{thm:fixed}]
By Proposition~\ref{prop:residual}, the common zero set
$\mathcal S=V(h_0,h_1,h_2)$ is nonempty and contained in $T\ne0$.
Choose $P=[U:V:1]\in\mathcal S$. By~\eqref{eq:three-criterion},
the polynomial $f$ in~\eqref{eq:affine-f} corresponding to this point
satisfies $M(f)M(f)^{(p)}=0$.
Proposition~\ref{prop:squarefree} implies that $f$ is square-free
and $y^2=f(x)$ defines a smooth supersingular curve of genus two.
\end{proof}

\begin{remark}\label{rem:char-three}
No separate construction is needed for characteristic three.
In this case $e=1$, the degrees of $b,d$ are $1,2$, and those of
$h_0,h_1$ are $6,6$. The total intersection multiplicity of
$h_0=0$ and $h_1=0$ is $36$, while the extraneous contribution is
at most $4$, leaving at least $32$.
Lemma~\ref{lem:simple} applies with $s_{e-1}=s_0=1$, and the translation
calculation also satisfies the required bound $6e=3(p-1)$.
\end{remark}

\subsection{The prescribed quotient and a moduli consequence}\label{subsec:main-proof}

We now choose $t$ to realize the prescribed elliptic curve and apply
Theorem~\ref{thm:fixed} with this value of $t$.
Once we have proved that the locus is nonempty, we can apply the
known dimension bounds for the supersingular bielliptic locus.

\begin{proof}[Proof of Theorem~\ref{thm:main} and
Corollary~\ref{cor:bielliptic}]
Let $E$ be the prescribed supersingular elliptic curve.
By Lemma~\ref{lem:elliptic}, choose $t\notin\{0,1,-1\}$ such that
$E_t\simeq E$. Theorem~\ref{thm:fixed} gives $U,V$ for which
$C_+$ is smooth and supersingular. These parameters satisfy
\eqref{eq:discriminant-open}, so the construction of
Section~\ref{sec:howe} applies.

The normalization $H$ has genus five by Lemma~\ref{lem:genus-five},
and $\pi_E:H\to E_t\simeq E$ has degree two.
Since $C_-\simeq C_+$, all factors in~\eqref{eq:jacobian} are
supersingular. Proposition~\ref{prop:jacobian} shows that $H$ is
supersingular and gives the required isogeny.
Proposition~\ref{prop:automorphisms} gives nonhyperellipticity and
the subgroup $\Dfour\subseteq\Aut_k(H)$.
This proves the theorem and the nonemptiness of $\Bmod_{E,5}^{\ssg}$.
Supersingular elliptic curves exist in every odd characteristic,
so the final assertion of the corollary follows.
\end{proof}

The known dimension bounds for the supersingular bielliptic locus
can now be applied for every supersingular elliptic curve $E$.

\begin{corollary}\label{cor:dimension}
For every supersingular elliptic curve $E$ over $k$,
\[
1\le\dim\Bmod_{E,5}^{\ssg}\le3.
\]
\end{corollary}
\begin{proof}
The discussion after Example~4.1 in~\cite[Section~4]{CDGLPS}
establishes these bounds whenever $\Bmod_{E,5}^{\ssg}$ is nonempty.
Corollary~\ref{cor:bielliptic} verifies this hypothesis for every $E$.
\end{proof}

The dimension statement concerns the entire locus of double covers
of $E$. For each fixed $t$, the set $\mathcal S$ of parameter values used
in our proof is finite. In particular, the present argument does not determine
the exact dimension of $\Bmod_{E,5}^{\ssg}$, nor does it assert that
the entire positive-dimensional locus has the additional $\Dfour$
action of our construction.

\begin{corollary}\label{cor:arbitrary-elliptic}
For any elliptic curve $E$ over $k$, there exist a smooth
nonhyperelliptic genus-five curve $H$, a degree-two morphism
$H\to E$, and a supersingular genus-two curve $C$ such that
$\Jac(H)\sim\Jac(C)^2\times E$ via an isogeny whose degree is
a power of two. Moreover, $\Aut_k(H)$ contains $\Dfour$.
\end{corollary}
\begin{proof}
Neither the choice of $t$ in Lemma~\ref{lem:elliptic} nor the
existence assertion of Theorem~\ref{thm:fixed} requires $E$ to be
supersingular. The same construction applies.
\end{proof}

\subsection{An example and the distinction from superspeciality}\label{subsec:example}

The isogeny decomposition also determines the possible $a$-numbers
of the supersingular curves constructed above.
We use this to explain the distinction from superspeciality and
give an explicit example in characteristic seven.

For an abelian variety $A/k$, let
$a(A)=\dim_k\operatorname{Hom}(\alpha_p,A[p])$ denote its $a$-number.
For a curve $C$, we write $a(C)=a(\Jac(C))$.
The isogeny in Proposition~\ref{prop:jacobian} has degree prime to $p$
and hence induces an isomorphism of the $p$-torsion group schemes.
For the supersingular curves in Theorem~\ref{thm:main}, we obtain
\begin{equation}\label{eq:a-number}
a(H)=2a(C_+)+a(E_t)=2a(C_+)+1\in\{3,5\}.
\end{equation}
Here $a(C_+)=2-\rank M$, and the Hasse--Witt matrix of a
supersingular curve of genus two has rank zero or one.

\begin{example}[Characteristic seven]\label{ex:seven}
Take $p=7$, $t=2$, and choose $U^2,V^2$ to be the two roots of
$g(z)=z^2-z+3$. Then $S=1$, $Q=3$, and
\[
f(x)=(x^4-x^2+3)(x-1)(x-2).
\]
First we check that $f$ is square-free. The discriminant of $g(z)$ is
$1-12=3\ne0$ in $\F_7$, so $U^2\ne V^2$. Furthermore,
\[
g(0)=3,\qquad g(1)=3,\qquad g(4)=1\quad\text{in }\F_7.
\]
Thus neither $U^2$ nor $V^2$ equals $0,1,t^2=4$, and
\eqref{eq:discriminant-open} holds.

Extracting the four coefficients of $f^3$ gives
\[
M=\begin{pmatrix}2&3\\1&5\end{pmatrix},\qquad
M^{(7)}=M,\qquad
M^2=\begin{pmatrix}7&21\\7&28\end{pmatrix}=0
\quad\text{in }\F_7.
\]
Hence the genus-two curve $C_+:y^2=f(x)$ is supersingular.

The intermediate quotient of $H$ of genus one is
$E_2:w^2=(x^2-1)(x^2-4)$. Its Legendre parameter is
$\lambda_2=((2-1)/(2+1))^2=4$ in $\F_7$, and
\[
D_3(4)=1+2\cdot4+2\cdot4^2+4^3=0\quad\text{in }\F_7.
\]
Thus $E_2$ is supersingular as well.

Consequently, the smooth projective normalization $H$ of the fiber
product over $\PP^1_x$ of
\[
\begin{aligned}
C_+:\quad y_+^2&=(x^4-x^2+3)(x-1)(x-2),\\
C_-:\quad y_-^2&=(x^4-x^2+3)(x+1)(x+2)
\end{aligned}
\]
is a supersingular nonhyperelliptic curve of genus five.
Indeed, $C_+\simeq C_-$ and
\[
\Jac(H)\sim\Jac(C_+)^2\times E_2.
\]
The discriminant $3$ of $g(z)$ is a nonsquare in $\F_7$,
so $U,V$ do not lie in $\F_7$. Nevertheless, both displayed
models depend only on $S=U^2+V^2$ and $Q=U^2V^2$,
so $H$ is defined over $\F_7$.
Finally, $M$ has rank one, hence $a(C_+)=1$ and
$a(H)=3$ by~\eqref{eq:a-number}. In particular, this example
is not superspecial.
\end{example}

The existence proof imposes $MM^{(p)}=0$, not $M=0$, and hence
does not settle the uniform existence of superspecial curves of genus
five. The construction takes place over the algebraically closed field $k$;
it does not ensure that the parameters $U,V,t$ can be chosen in
$\F_p$ or $\F_{p^2}$.
When $k=\overline{\F}_p$, any constructed curve is of course defined
over some finite extension, as only finitely many algebraic coefficients
are involved.

\section*{Acknowledgements}
This work was supported by JSPS KAKENHI Grant Number JP23K12949.

\section*{Use of generative AI}
ChatGPT (OpenAI) was used to help carry out the proof strategy
developed by the author, in particular to compute and check
intersection multiplicities. It was also used to identify relevant
literature and to help draft, translate, and revise the manuscript.
The author has reviewed the mathematical arguments and takes full
responsibility for the contents of this paper.

\end{document}